\documentclass[11pt]{amsart}
\usepackage[T1]{fontenc}
\usepackage{lmodern}
\usepackage[margin=0.85in]{geometry}
\usepackage{amsmath,amssymb,amsthm,mathtools}
\usepackage{microtype}
\usepackage{xcolor}
\usepackage{tikz}
\usetikzlibrary{arrows.meta,calc}
\definecolor{ink}{HTML}{172E48}
\definecolor{muted}{HTML}{50657C}
\definecolor{axis}{HTML}{8A9BA9}
\definecolor{low}{HTML}{5844A0}
\definecolor{high}{HTML}{00766C}
\definecolor{cut}{HTML}{B54C0D}
\definecolor{wash}{HTML}{FFF0D9}

\usepackage[colorlinks=true,linkcolor=blue!55!black,citecolor=blue!55!black,urlcolor=blue!55!black]{hyperref}
\hypersetup{pdftitle={The Homothety Conjecture for Centrally Symmetric Planar Convex Bodies and Bodies of Revolution},pdfauthor={Alina Stancu}}

\newtheorem{theorem}{Theorem}
\newtheorem{proposition}{Proposition}
\newtheorem{lemma}{Lemma}
\newtheorem{corollary}{Corollary}
\newcommand{\R}{\mathbb R}
\newcommand{\Sph}{\mathbb S}
\newcommand{\Id}{\mathrm{Id}}
\newcommand{\one}{\mathbf 1}

\newcommand{\dd}{\,\mathrm d}

\title[The Homothety Conjecture for Bodies of Revolution]{The Homothety Conjecture for Centrally Symmetric\\
Planar Convex Bodies and Bodies of Revolution}

\author{Alina Stancu}
\address{Department of Mathematics and Statistics, Concordia University,
Montr\'eal, Quebec, Canada}
\email{\href{mailto:alina.stancu@concordia.ca}{alina.stancu@concordia.ca}}
\thanks{A. Stancu is partially supported by the NSERC Discovery grant 2023-03926 and the FRQ grant 2025-364224.}
\date{}

\begin{document}

\begin{abstract} We prove that if a centrally symmetric convex body of revolution in \(\R^n\),
\(n\ge3\), is homothetic to one of its convex
floating bodies \(K_t\) for some \(0<t<|K|/2\), then it is an ellipsoid.
In dimension two, we prove that if a centrally symmetric planar convex body \(K\) is
homothetic to one of its convex floating bodies \(K_t\) for some
\(0<t<|K|/2\), then \(K\) is an ellipse.
\end{abstract}

\maketitle

\section{Introduction}

Every ellipsoid is homothetic to each of its convex floating bodies of
positive volume. Does homothety to a \emph{single} floating body
characterize ellipsoids? This question, posed by Sch\"utt and
Werner~\cite{SW94}, is known as the homothety conjecture. Recent
counterexamples in the plane~\cite{ANRSY} show that the answer depends
on the class of bodies under consideration. In this paper, we give an
affirmative answer for all centrally symmetric planar convex bodies
and, in dimensions \(n\ge3\), for centrally symmetric convex bodies
of revolution and their invertible affine images.

Let \(K\subset\R^n\) be a convex body of volume \(|K|\). For
\(0<t<|K|/2\) and \(u\in\Sph^{n-1}\), let \(a(t,u)\) be the unique
number for which
\[
  \bigl|K\cap\{x\in\R^n:x\cdot u\ge a(t,u)\}\bigr|=t.
\]
The convex floating body of \(K\), introduced independently by
B\'ar\'any and Larman~\cite{BL} and by Sch\"utt and Werner~\cite{SW}, is
\[
  K_t=\bigcap_{u\in\Sph^{n-1}}\{x\in\R^n:x\cdot u\le a(t,u)\}.
\]
An invertible affine map \(T(x)=Ax+b\) sends caps to caps and
multiplies their volumes by \(|\det A|\). Consequently,
\((TK)_{|\det A|t}=T(K_t)\). Since the floating bodies of a Euclidean
ball are concentric balls, this also explains the assertion for
ellipsoids. For background on the surface of flotation and related
homothety problems, we also refer to the survey~\cite[Sections~9.5 and~9.6.6]{ARSY}.

The first results on the conjecture concerned caps of small volume.
Sch\"utt and Werner~\cite{SW94} proved that \(K\) is an ellipsoid if
\(K_{t_j}\) is homothetic to \(K\), with a common centre of homothety,
along a sequence \(t_j\to0\). Stancu showed that a single sufficiently
small cap volume suffices, first for bodies of class \(C^4_+\)~\cite{St06}
and then for bodies of class \(C^2_+\)~\cite[Corollary~3.2]{St09}.
The subscript indicates everywhere positive Gauss curvature. Werner and
Ye~\cite{WY} removed the regularity assumptions. The smallness
condition is of the form \(0<t<t_0(K)\). For the unit balls of
\(\ell_p^n\), \(1\le p\le\infty\), and their affine images, Werner
and Ye also settled the conjecture for the full range of cap volumes.

A different question is whether homothety throughout an interval of
cap volumes suffices when the interval need not approach zero.
Fish, Ryabogin, Sun and Yaskin~\cite[Theorem~5.2]{FRSY}
proved that a planar convex body containing the origin in
its interior and satisfying \(K_t=\lambda(t)K\), with
\(\lambda(t)>0\), throughout a nonempty open interval
is an ellipse. In dimensions \(n\ge3\), they obtained
the corresponding conclusion for \(C^\infty\)
origin-symmetric bodies when the interval is of the form
\((t_0,|K|/2)\)~\cite[Theorem~5.1]{FRSY}.

For a single cap volume, the planar results in~\cite{ANRSY} bring out the role of
symmetry. For every compact interval \(J\subset(0,1/2)\), the authors
proved the conjecture for origin-symmetric bodies sufficiently close
to the disk, provided \(t/|K|\in J\). The neighbourhood of the disk
depends on \(J\). They also constructed nonelliptical examples
arbitrarily close to the disk, with \(t/|K|\) tending to \(1/2\).
These examples lack central symmetry, yet possess the reflection
symmetries of a regular polygon with an odd number of sides
\cite[Theorem 1.2 and Section 4]{ANRSY}. Thus even several axes of
reflection do not suffice in the absence of central symmetry.

In both of our results a single \(t\) anywhere in \((0,|K|/2)\)
suffices. We impose no regularity assumptions on \(\partial K\).

\begin{theorem}\label{thm:main}
Let \(K\) be a centrally symmetric convex body of revolution in
\(\R^n\), \(n\ge3\). If \(K_t\) is a positive homothetic copy of
\(K\) for some \(0<t<|K|/2\), then \(K\) is an ellipsoid.
The same conclusion holds for invertible affine images of such bodies.
Conversely, every ellipsoid is homothetic to each of its floating
bodies in this range.
\end{theorem}

In the plane, central symmetry alone suffices, without any assumption
of proximity to the disk or of symmetry about a line. Under the
latter symmetry assumption, the argument of Theorem~\ref{thm:main} can also be
adapted to show that \(K\) is an ellipse. In the first version of
this paper, we used an argument similar to that of
Proposition~\ref{prop:higher}, which, somewhat surprisingly, was more
involved in the plane than in higher dimensions. A more direct
argument led to a simplification of the proof in all dimensions
and eventually yielded a stronger result in the plane.

\begin{theorem}\label{thm:planar-general}
Let \(K\) be a centrally symmetric planar convex body. If \(K_t\)
is a positive homothetic copy of \(K\) for some \(0<t<|K|/2\),
then \(K\) is an ellipse.
\end{theorem}

Ryabogin, Yaskin and Zvavitch have informed
us in a  private communication that they have obtained an independent
proof of Theorem~\ref{thm:planar-general}.
Related homothety problems involving the body of buoyancy
have recently been investigated by Zawalski~\cite[Theorems~2 and~3]{Zawalski}.
In particular, he showed that if the body of flotation of a
planar convex body of class \(C^2\) is homothetic to its body
of buoyancy, then the affine arc length cut off by each chord
of flotation is constant. Under the additional assumption
that this length equals one third of the total affine
perimeter, he proved that the body is an ellipse.

By affine covariance, it suffices to prove Theorem~\ref{thm:main}
before applying an affine transformation. In both theorems, the
centre of symmetry of \(K\) is also the centre of symmetry of
\(K_t\). Placing it at the origin, we therefore have
\(K_t=\lambda K\) with \(0<\lambda<1\).

The geometric starting point of both proofs is a theorem of Meyer and
Reisner~\cite[Theorem 3]{MR}. For a centrally symmetric body, each
cutting hyperplane supports \(K_t\) at the centroid of the section
it cuts from \(K\). Thus, if \(K_t=\lambda K\), the centroid of this
section is \(\lambda X_K(u)\), where \(X_K(u)\) is the support point
of \(K\) with outer normal \(u\). Meyer and Reisner's earlier characterization
of ellipsoids~\cite[Theorem~1]{MR1989} uses the collinearity of the centroids of
all sections in each parallel family. Here the homothety determines
the centroid of just one section in each direction. In the plane this says that the midpoint of each
cutting chord is the point of contact of that chord with \(\lambda K\).

For bodies of revolution, taking the axis along \(e_n\), we use
this centroid identity twice, with the two volume-preserving
linear transformations
\[
  x\longmapsto x+s x_n e_1,\qquad
  x\longmapsto x+s x_1 e_n.
\]
Let \((R(\theta),Z(\theta))\) be the point on the meridian with
outer normal \((\cos\theta,\sin\theta)\). Applying the divergence
theorem to the two associated vector fields on the same cap and
using the symmetries of \(K\), we find that the positive functions
\[
  B_1(\theta)=Z(\theta)\cos\theta,\qquad
  B_2(\theta)=R(\theta)\sin\theta,\qquad 0<\theta<\pi/2,
\]
satisfy the same integral equation with a nonnegative kernel.
Consequently, each value of \(B_1/B_2\) is a weighted average of
its values along the meridian. A maximum principle then forces the quotient
to be constant. If its value is \(c\), then \((cR,Z)\) is normal to
the meridian, so \(cR^2+Z^2\) is constant along it. This identifies
the meridian as an ellipse. Geometrically, the homothety condition forces the meridian to be
invariant under a one-parameter group of affine rotations whose
nontrivial orbits are ellipses.

In the plane, we use the same two linear transformations together
with the area-preserving deformation
\((x_1,x_2)\mapsto(e^s x_1,e^{-s}x_2)\).
We show that the three normal velocities are linearly dependent.
The key observation concerns the triangle formed by the two
endpoints of a cutting chord and the antipode of the corresponding
support point. When \(\lambda=1/2\), all three sides are tangent
to \(\tfrac12 K\) at their midpoints, and the motion of the
triangle gives a direct proof. For arbitrary \(\lambda\), we use
the motion of the chord endpoints.

The proof is based on a contradiction between the number of
double zeros of a suitably chosen affine variation and the number
of double zeros forced by the homothety assumption.
Indeed, if the three normal velocities were linearly independent,
we could choose a linear combination with exactly two simple
zeros and one or two double zeros, counting antipodal points
only once. Yet a double zero at the antipode of the support
point forces double zeros at both chord endpoints, giving at
least three.

Linear dependence means that there exists a nonzero trace-zero
matrix \(M\) such that
\[
 \langle Mx,\nu_K(x)\rangle=0
 \qquad\text{for every }x\in\partial K.
\]
In other words, the vector field \(x\mapsto Mx\) is everywhere
tangent to \(\partial K\), and hence
\(e^{sM}K=K\) for every \(s\in\mathbb R\).
Since \(K\) is a convex body containing the origin in its
interior, this one-parameter group is bounded and, after a
linear change of coordinates, becomes a nontrivial group of
rotations. Consequently, up to a linear transformation, \(K\) is a disk.

The paper is structured as follows.
Section~\ref{sec:regularity} contains the regularity needed for
the proof from the homothety assumption, using Hadwiger's
inequality for sectional moments of inertia~\cite{Had}.
Most of the results in this section are known and are presented
here in a unified framework suited to our purposes.

Indeed, since \(K_t\) is strictly convex by Meyer and
Reisner~\cite[Theorem~3(b)]{MR}, so is \(K\) by homothety.
Moreover, Werner and Ye~\cite[Lemma~2]{WY} showed that the
homothety assumption implies that \(\partial K\) is of
class \(C^1\). It follows from Meyer and
Reisner~\cite[Corollary~2 and Theorem~3(c)]{MR} that \(K_t\)
is of class \(C^2_+\), and hence so is \(K\).

Our alternative argument also yields a short proof of the planar interval rigidity
theorem of Fish, Ryabogin, Sun and Yaskin~\cite[Theorem~5.2]{FRSY}
in the centrally symmetric case.

Section~\ref{sec:kernel} begins with a flux identity valid in all
dimensions, which leads to a meridian integral equation with a
nonnegative kernel for bodies of revolution. In
Section~\ref{sec:maximum}, we apply a maximum principle and exploit
the connectedness of the set of latitudes at which the kernel is
positive along the diagonal. In Section~\ref{sec:conclusion}, we
complete the proof of Theorem~\ref{thm:main}. Finally,
Section~\ref{sec:planar-general} is devoted to the planar case,
where we prove Theorem~\ref{thm:planar-general}.
\section{Regularity under the homothety assumption}
\label{sec:regularity}

Throughout this section \(K=-K\) and \(0<t<|K|/2\). We do not assume
that \(K\) is a body of revolution. For \(p\ne0\), put \(u=p/|p|\) and
extend the cutting height by homogeneity, \(a(t,p)=|p|a(t,u)\).
Write
\[
 Q(t,p)=K\cap\{x:x\cdot p\ge a(t,p)\},\qquad
 S(t,p)=K\cap\{x:x\cdot p=a(t,p)\}.
\]
Let \(C(t,p)\) and \(m(t,p)\) denote the centroids of the cap \(Q(t,p)\)
and the section \(S(t,p)\), respectively, and let \(A(t,p)\) be the
\((n-1)\)-dimensional volume of \(S(t,p)\).

Meyer and Reisner~\cite[Theorem~3(a), (b), (d)]{MR} proved that
\(K_t\) is strictly convex and that each cutting hyperplane supports
\(K_t\) at the centroid of its section. They also credit K.~Ball
with an independent proof of the convexity of the flotation surface
\cite[remark following Theorem~3]{MR}. In particular, if
\(K_{t_0}=\lambda K\), then \(K\) is strictly convex and
\begin{equation}\label{eq:MR_identities}
 a(t_0,u)=\lambda h(u),\qquad m(t_0,u)=\lambda X(u),
\end{equation}
where \(h=h_K\) and \(X(u)\) is the support point of \(K\) with
outer normal \(u\).

Werner and Ye~\cite[Lemma~2]{WY} showed that homothety implies
\(C^1\) regularity of \(\partial K\). For a strictly convex, centrally
symmetric body with \(C^1\) boundary, Meyer and Reisner established
the positive definiteness of the quadratic form governing the
curvature of the flotation surface and the \(C^2\) regularity of
that surface~\cite[Corollary~2 and Theorem~3(c)]{MR}.
We give an alternative proof of \eqref{eq:MR_identities} and of the
regularity needed below.
Our argument relies on a classical observation of Dupin,
namely that the variation of the cap centroid with respect
to the normal is governed by the moments of inertia of the
cutting section. For a modern formulation and proof of
Dupin's third theorem, see Ryabogin~\cite{Ry}.
We combine this observation with Hadwiger's inequality
for sectional moments of inertia to compare caps of
different volumes and obtain a uniform lower bound
for the principal radii of curvature.
We then use homothety to deduce
that \(\partial K\) is \(C^\infty\).

\subsection{First variations}

For the parametrization \(x\cdot p=1\), the cap volume derivative
is due to Meyer and Reisner~\cite[Lemma~5]{MR1989}. Huang, Slomka
and Werner~\cite[(2.5)--(2.6)]{HSW} give the corresponding formulas
for the volume and the first moments. We present a version for a
continuous integrand allowing
both parameters \(p\) and \(s\) of the cutting hyperplane
\(\{x:x\cdot p=s\}\) to vary.

\begin{proposition}\label{prop:first-var}
Let \(f\in C(K)\) and set
\[
 V_f(p,s)=\int_{K\cap\{x:x\cdot p\ge s\}} f(x)\dd x.
\]
On the open set of pairs \((p,s)\) for which \(p\ne0\) and the plane
\(x\cdot p=s\) meets \(\operatorname{int}K\), the function \(V_f\)
is \(C^1\) and
\begin{equation}\label{eq:first-var}
 DV_f(p,s)[\dot p,\dot s]
 =\frac1{|p|}\int_{K\cap\{x:x\cdot p=s\}}
 f(x)(x\cdot\dot p-\dot s)\dd S(x).
\end{equation}
\end{proposition}

\begin{proof}
Fix \((p,s)\), let \(e=p/|p|\) and decompose \(x=y+ze\), with
\(y\in e^\perp\) and \(z\in\R\). Extend \(f\) by zero outside
\(K\), writing \(\widetilde f\) for the extension, and denote by
\(P\) the orthogonal projection of \(K\) onto \(e^\perp\).

On each line \(y+\R e\), the perturbed half-space
\[
 \{x:x\cdot(p+\varepsilon\dot p)\ge s+\varepsilon\dot s\}
\]
is given, for sufficiently small \(|\varepsilon|\), by
\[
 z\ge \tau_\varepsilon(y)
 =\frac{s+\varepsilon(\dot s-y\cdot\dot p)}
        {|p|+\varepsilon e\cdot\dot p}.
\]
Let \(\tau_0=s/|p|\), so that \(x_0(y)=y+\tau_0 e\) is the
intersection of the line \(y+\R e\) with the original cutting
hyperplane.

By Fubini's theorem,
\[
 \frac{V_f(p+\varepsilon\dot p,s+\varepsilon\dot s)-V_f(p,s)}
      {\varepsilon}
 =-\int_P\frac1\varepsilon
 \int_{\tau_0}^{\tau_\varepsilon(y)}
 \widetilde f(y+ze)\dd z\dd y.
\]
To evaluate the limit as \(\varepsilon\to0\), observe that
\[
 \frac{\tau_\varepsilon(y)-\tau_0}{\varepsilon}
 =\frac{\dot s-x_0(y)\cdot\dot p}
        {|p|+\varepsilon e\cdot\dot p}.
\]
Consequently, whenever \(\widetilde f\) is continuous at
\(x_0(y)\), we have
\[
 -\frac1\varepsilon
 \int_{\tau_0}^{\tau_\varepsilon(y)}
 \widetilde f(y+ze)\dd z
 \longrightarrow
 \widetilde f(x_0(y))
 \frac{x_0(y)\cdot\dot p-\dot s}{|p|}.
\]
Since the cutting hyperplane meets \(\operatorname{int}K\),
its intersection with \(\partial K\) is the relative boundary
of the section and has zero \((n-1)\)-dimensional measure.
Thus the above convergence holds for almost every \(y\in P\).

Moreover, for sufficiently small \(|\varepsilon|\),
\[
 \left|\frac1\varepsilon
 \int_{\tau_0}^{\tau_\varepsilon(y)}
 \widetilde f(y+ze)\dd z\right|
 \leq \|f\|_\infty
 \frac{|\dot s-x_0(y)\cdot\dot p|}
      {|p|+\varepsilon e\cdot\dot p}
 \leq \frac{2\|f\|_\infty}{|p|}
 \bigl(|\dot s|+|x_0(y)|\,|\dot p|\bigr).
\]
The right-hand side is uniformly bounded on the compact set
\(P\). The dominated convergence theorem now gives
\eqref{eq:first-var}, since the map \(y\mapsto x_0(y)\)
is an isometry from \(e^\perp\) onto the original cutting
hyperplane.

Finally, for nearby hyperplanes \(x\cdot p'=s'\), we use
the same coordinates. Their graphs have height
\[
 z=\frac{s'-y\cdot p'}{e\cdot p'}
\]
and surface Jacobian \(|p'|/(e\cdot p')\).
Another application of the dominated convergence theorem
on \(P\) gives the continuity of the section integrals of
\(f\) and \(x_i f\), and hence of all first partial
derivatives of \(V_f\).
\end{proof}

\begin{corollary}\label{cor:cut-identity}
For \(p\ne0\) we have
\[
 \nabla_p a(t,p)=m(t,p),\qquad
 \partial_t a(t,p)=-\frac{|p|}{A(t,p)}.
\]
\end{corollary}
\begin{proof}
At \(s=a(t,p)\), Proposition~\ref{prop:first-var} gives
\[
 \nabla_p V_1(p,s)=\frac{A(t,p)}{|p|}\,m(t,p),\qquad
 \partial_s V_1(p,s)=-\frac{A(t,p)}{|p|}<0.
\]
The assertions then follow by implicit differentiation of
\(V_1(p,a(t,p))=t\).
\end{proof}

We next relate the two centroids by varying the cap volume while
keeping the normal fixed.

\begin{lemma}\label{lem:cap-centroid}
For \(p\ne0\),
\[
 \partial_t\bigl(tC(t,p)\bigr)=m(t,p).
\]
\end{lemma}
\begin{proof}
Since \(tC(t,p)=\int_{Q(t,p)}x\dd x\), applying
\eqref{eq:first-var} to each coordinate and using
Corollary~\ref{cor:cut-identity} gives
\[
 \partial_t\bigl(tC(t,p)\bigr)
 =-\frac{\partial_t a(t,p)}{|p|}\int_{S(t,p)}x\dd S(x)
 =m(t,p).\qedhere
\]
\end{proof}

Let \(M_t(K)\) be the Ulam floating body, the convex hull of the
centroids \(C(t,u)\), \(u\in\Sph^{n-1}\). The support function
description below is the unweighted case of Huang, Slomka and
Werner~\cite[Proposition~2.1]{HSW}, based on the metronoid
construction of Huang and Slomka~\cite[Proposition~2.1]{HS}.
The Hessian formula expresses in terms of support functions the
relation between curvature and sectional inertia in Dupin's third
theorem~\cite{Dupin}. For a modern account, see Ryabogin~\cite{Ry}.
For the corresponding directional calculation, see Florentin, Sch\"utt,
Werner and Zhang~\cite[proof of Theorem~1.1]{FSWZ}.

\begin{lemma}\label{lem:cap-moment}
Define \(H_t(0)=0\) and, for \(p\ne0\),
\[
 H_t(p)=\int_{Q(t,p)}x\cdot p\dd x.
\]
Then \(H_t=t h_{M_t(K)}\) and \(\partial_t H_t(p)=a(t,p)\).
Writing \(S=S(t,p)\) and \(m=m(t,p)\), we have
\begin{equation}\label{eq:inertia}
 \nabla_p H_t(p)=tC(t,p),\qquad
 D^2_p H_t(p)=\frac1{|p|}\int_S(x-m)\otimes(x-m)\dd S(x).
\end{equation}
\end{lemma}

\begin{proof}
Among measurable subsets of \(K\) of volume \(t\), the cap \(Q(t,p)\)
maximizes the integral of \(x\cdot p\). Indeed, for any measurable
\(E\subset K\) with \(|E|=t\), the sets \(Q(t,p)\setminus E\)
and \(E\setminus Q(t,p)\) have equal volume. On the former,
\(x\cdot p\ge a(t,p)\), whereas on the latter, \(x\cdot p<a(t,p)\).
Taking \(E=Q(t,u)\) for each \(u\in\Sph^{n-1}\), we obtain
\[
 h_{M_t(K)}(p)=\max_{u\in\Sph^{n-1}}p\cdot C(t,u)
 =\frac{H_t(p)}{t}.
\]
Since \(H_t(p)=p\cdot(tC(t,p))\), Lemma~\ref{lem:cap-centroid}
gives \(\partial_t H_t(p)=p\cdot m=a(t,p)\).

Now fix \(t\). Differentiating \(H_t\) in the direction \(v\) gives
\[
 D_pH_t(p)[v]=tC(t,p)\cdot v+
 \frac{a(t,p)}{|p|}\int_S (x-m)\cdot v\dd S(x).
\]
The last integral vanishes by the definition of \(m\). Differentiating
the resulting gradient coordinate by coordinate gives
\[
 D_p^2H_t(p)v
 =\frac1{|p|}\int_S x\bigl((x-m)\cdot v\bigr)\dd S(x).
\]
Replacing \(x\) outside the parentheses by \(x-m\) leaves the
integral unchanged. This proves \eqref{eq:inertia}. The section
moments are continuous by the argument in Proposition~\ref{prop:first-var},
so \(H_t\) is \(C^2\) away from the origin.
\end{proof}

\subsection{Concavity of sectional inertia}

For a convex body \(D\subset\R^d\) with centroid \(m_D\) and a
unit vector \(v\), write
\[
 I_v(D)=\int_D\bigl((x-m_D)\cdot v\bigr)^2\dd x
       =\min_{b\in\R}\int_D(x\cdot v-b)^2\dd x.
\]
The second equality follows by completing the square. It shows that
\(I_v\) is monotone under inclusion, with strict inequality when
one body is contained in the interior of the other. Indeed, one
may evaluate both integrals at the minimizer for the larger body.

\begin{lemma}[Hadwiger {\cite[Sections~2.1--2.2]{Had}}]\label{lem:hadwiger}
For convex bodies \(D_0,D_1\subset\R^d\) and \(0<\eta<1\),
\[
 I_v\bigl((1-\eta)D_0+\eta D_1\bigr)^{1/(d+2)}
 \ge (1-\eta)I_v(D_0)^{1/(d+2)}+\eta I_v(D_1)^{1/(d+2)}.
\]
\end{lemma}

Here \(I_v\) is Hadwiger's moment of inertia about the hyperplane
through the centroid perpendicular to \(v\). When \(d=1\), the
inequality follows at once from \(I_v(D)=|D|^3/12\).

Fix \(u\in\Sph^{n-1}\) and identify the parallel sections of \(K\)
with subsets of \(u^\perp\) by writing
\[
 D_s=(K\cap\{x:x\cdot u=s\})-su,\qquad -h(u)<s<h(u).
\]
For any unit vector \(v\in u^\perp\), the function
\[
 g_{u,v}(s)=I_v(D_s)^{1/(n+1)}
\]
is concave. Indeed,
\((1-\eta)D_s+\eta D_r\subseteq D_{(1-\eta)s+\eta r}\)
by convexity of \(K\), so the assertion follows from
Lemma~\ref{lem:hadwiger} with \(d=n-1\) and monotonicity under
inclusion. Since \(D_{-s}=-D_s\), the function \(g_{u,v}\) is even
and hence nonincreasing on \([0,h(u))\). If \(K\) is strictly convex
and \(s\ne r\), each point of the Minkowski combination comes from
an interior point of a segment joining two distinct points of \(K\).
The combination is then contained in the relative interior of the
intermediate section, so \(g_{u,v}\) is strictly concave.

\subsection{Positive curvature under the homothety assumption}

We first recover the supporting hyperplane and centroid assertions
of Meyer and Reisner~\cite[Theorem~3]{MR}. Fix
\(0<t_1<t_2<|K|/2\) and write \(p=|p|u\ne0\). The corresponding
section heights satisfy \(0<s_2:=a(t_2,u)<s_1:=a(t_1,u)\).
For each unit vector \(v\in u^\perp\), \eqref{eq:inertia} gives
\[
 D^2(H_{t_2}-H_{t_1})(p)[v,v]
 =\frac{I_v(D_{s_2})-I_v(D_{s_1})}{|p|}\ge0.
\]
Since \(x-m(t,p)\in p^\perp\) for every \(x\in S(t,p)\),
\eqref{eq:inertia} gives \(D^2H_t(p)\,p=0\) for both \(t=t_1\)
and \(t=t_2\). Write an arbitrary vector \(w\in\R^n\) as
\[
w=v+\alpha p,\qquad v\in p^\perp.
\]
Setting \(F=H_{t_2}-H_{t_1}\), we obtain
\[
\begin{aligned}
D^2F(p)[w,w]
&=D^2F(p)[v,v]
+2\alpha D^2F(p)[v,p]
+\alpha^2D^2F(p)[p,p]\\
&=D^2F(p)[v,v]\geq0.
\end{aligned}
\]
Thus \(F\) has a positive semidefinite Hessian away from the origin
and is convex along every segment avoiding the origin. It is continuous
at the origin by homogeneity and boundedness on the unit sphere.
If \(0\in[x,y]\), choose a unit vector
\(v\perp(y-x)\). For every \(\varepsilon>0\), the translated
segment \([x+\varepsilon v,y+\varepsilon v]\) avoids the
origin. Hence, for every \(s\in[0,1]\),
\[
 F((1-s)x+sy+\varepsilon v)
 \leq (1-s)F(x+\varepsilon v)+sF(y+\varepsilon v).
\]
Letting \(\varepsilon\to0\) and using the continuity of \(F\)
proves its convexity on all of \(\R^n\).

For fixed \(t\), Lemma~\ref{lem:cap-moment} now gives
\[
 \frac{H_{t+\varepsilon}(p)-H_t(p)}{\varepsilon}
 \longrightarrow a(t,p)\qquad(\varepsilon\downarrow0),
\]
where \(a(t,0)=0\). Each quotient is convex and positively homogeneous.
Its limit is therefore a support function, necessarily \(h_{K_t}\)
by the half-space definition of \(K_t\). Corollary~\ref{cor:cut-identity}
shows that this support function is differentiable for \(p\ne0\),
with gradient \(m(t,p)\). Thus \(K_t\) is strictly convex and the
unique point of contact of each cutting hyperplane is the section
centroid. Under homothety this proves \eqref{eq:MR_identities}.

The same calculation recovers an integral representation
of the Ulam floating body due to Molchanov and
Turin~\cite[Corollary~6.4]{MT}.
Indeed, since \(H_t(p)\to0\) as \(t\downarrow0\),
integration of \(\partial_tH_t(p)=h_{K_t}(p)\) yields
\[
 h_{M_t(K)}(p)=\frac1t\int_0^t h_{K_r}(p)\dd r.
\]
In other words, \(M_t(K)\) is the Minkowski average
of the convex floating bodies \(K_r\), \(0<r<t\).

As an application of the preceding identities, we give a
short alternative proof, in the centrally symmetric case,
of the planar interval rigidity theorem of Fish, Ryabogin,
Sun and Yaskin~\cite[Theorem~5.2]{FRSY}. We do not need to assume regularity of \(K\), because
it follows directly from the difference
of two cap moment functions that its support function \(h_K\) is \(C^2\).

\begin{corollary}\label{cor:interval-rigidity}
Let \(K\subset\R^2\) be an origin-symmetric convex body.
Suppose that there exists a nonempty open interval
\(J\subset(0,|K|/2)\) such that
\[
K_t=\lambda(t)K,\qquad \lambda(t)>0,\qquad t\in J.
\]
Then \(K\) is an ellipse.
\end{corollary}

\begin{proof}
Let \(h=h_K\) and denote by \(\ell(t,\theta)\) the length
of the cutting chord with outer unit normal
\(u(\theta)=(\cos\theta,\sin\theta)\).
We abbreviate \(h(u(\theta))\) and \(a(t,u(\theta))\)
to \(h(\theta)\) and \(a(t,\theta)\), respectively.
Since \(a(t,\cdot)=h_{K_t}\), as established above,
the homothety assumption gives
\[
 a(t,\theta)=\lambda(t)h(\theta).
\]
As \(h(\theta)>0\), Corollary~\ref{cor:cut-identity}
implies that \(\lambda\) is differentiable on \(J\) and
\[
 \lambda'(t)h(\theta)
 =\partial_t a(t,\theta)
 =-\frac{1}{\ell(t,\theta)}.
\]
Consequently,
\[
 \ell(t,\theta)=\frac{c(t)}{h(\theta)},\qquad
 c(t)=-\frac{1}{\lambda'(t)}>0.
\]

Identify \(H_t\) with its restriction to \(\Sph^1\) by
\(
 H_t(\theta)=H_t(u(\theta))\).
The chain rule gives
\[
 H_t'(\theta)=\nabla H_t(u)\cdot u'
\]
and
\[
 H_t''(\theta)
 =D^2H_t(u)[u',u']+\nabla H_t(u)\cdot u''.
\]
Since \(u''=-u\), writing \(
 v(\theta)=u'(\theta)=(-\sin\theta,\cos\theta),
\) we obtain
\[
 H_t''(\theta)
 =D^2H_t(u)[v,v]-\nabla H_t(u)\cdot u.
\]
By Euler's identity for positively homogeneous functions
of degree one,
\[
 \nabla H_t(u)\cdot u=H_t(u).
\]
Consequently,
\[
 H_t''(\theta)+H_t(\theta)=D^2H_t(u)[v,v].
\]

In dimension two, the section \(S(t,u)\) is a chord of
length \(\ell=\ell(t,\theta)\) with midpoint \(m\). Parametrizing it by
\[
 x=m+sv,\qquad -\frac{\ell}{2}\leq s\leq\frac{\ell}{2},
\]
we have \((x-m)\cdot v=s\) and \(\dd S(x)=\dd s\).
Since \(|u|=1\), the sectional inertia identity \eqref{eq:inertia} gives
\[
 H_t''(\theta)+H_t(\theta)
 =\int_{-\ell/2}^{\ell/2}s^2\dd s
 =\frac{\ell^3}{12}
 =\frac{c(t)^3}{12h(\theta)^3},
\]
where the primes on \(H_t\) denote differentiation with
respect to \(\theta\).

Fix \(t_1,t_2\in J\), with \(t_1<t_2\).
Since \(\partial_t H_t(\theta)=\lambda(t)h(\theta)\),
integration yields
\[
 H_{t_2}(\theta)-H_{t_1}(\theta)
 =h(\theta)\int_{t_1}^{t_2}\lambda(r)\dd r.
\]
Since both cap moment functions are \(C^2\) by \eqref{eq:inertia}
and the integral of \(\lambda\) is positive, \(h\in C^2(\Sph^1)\).
Applying the operator \(d^2/d\theta^2+1\) to both sides
and using the preceding identity, we obtain
\[
 \bigl(h''(\theta)+h(\theta)\bigr)
 \int_{t_1}^{t_2}\lambda(r)\dd r
 =\frac{c(t_2)^3-c(t_1)^3}{12h(\theta)^3}.
\]
It follows that
\[
 h^3(h''+h)=C
\]
for some constant \(C>0\), where positivity follows from
convexity and the fact that \(h''+h\) cannot vanish
identically.

For completeness, multiplying \(h''+h=Ch^{-3}\) by \(2h'\)
and integrating, we obtain
\[
 (h')^2+h^2+Ch^{-2}=E
\]
for some constant \(E\). Hence, setting \(g=h^2\), we find
\[
 g''+4g=2E.
\]
Therefore,
\[
 h(\theta)^2=\frac E2+A\cos2\theta+B\sin2\theta
\]
for some constants \(A,B\in\R\). Since \(h>0\), the
right-hand side is the restriction to \(\Sph^1\) of a
positive definite quadratic form. Thus \(h\) is the
support function of an origin-centred ellipse.
\end{proof}

\medskip
\noindent\emph{A uniform curvature bound.}
Suppose \(K_{t_0}=\lambda K\). Then \(K\) is strictly convex, so
each \(g_{u,v}\) is strictly concave. Choose \(s_0>0\) with
\(2s_0<\min_u a(t_0,u)\). As \((u,v)\) ranges over orthonormal pairs,
the difference
\[
 g_{u,v}(0)-g_{u,v}(s_0)
\]
has a positive minimum \(\gamma\). Indeed, strict positivity follows
from evenness and strict concavity, and continuity follows from
continuity of the section moments on secant planes, as in the proof
of Proposition~\ref{prop:first-var}. By concavity, for
\(s_0\le s'<s<h(u)\),
\[
 g_{u,v}(s')-g_{u,v}(s)\ge\frac{\gamma}{s_0}(s-s').
\]
Choose \(\varepsilon_0>0\) so that \(t_0+\varepsilon_0<|K|/2\) and
\(a(t_0+\varepsilon_0,u)>s_0\) for every \(u\). On the compact
family of sections with heights \(a(r,u)\),
\(t_0\le r\le t_0+\varepsilon_0\), the areas are bounded above
by \(A_{\max}\) and the values of \(g_{u,v}\) are bounded below
by some \(\beta>0\). Take \(s=a(t_0,u)\) and
\(s'=a(t_0+\varepsilon,u)\), where \(0<\varepsilon\le\varepsilon_0\).
By Corollary~\ref{cor:cut-identity}, \(s-s'\ge\varepsilon/A_{\max}\).
Raising the values of \(g_{u,v}\) to the power \(n+1\) gives
\[
 I_v(D_{s'})-I_v(D_s)\ge c\varepsilon,\qquad
 c=\frac{(n+1)\beta^n\gamma}{s_0 A_{\max}}>0.
\]
Since \(D^2|\cdot|(p)[v,v]=1/|p|\) for unit \(v\perp p\),
\eqref{eq:inertia} and the same convexity argument as above show that
\[
 \frac{H_{t_0+\varepsilon}-H_{t_0}}{\varepsilon}-c|\cdot|
\]
is convex. Passing to the limit shows that \(a(t_0,\cdot)-c|\cdot|\)
is the support function of a compact convex set \(L\). Consequently
\[
 K_{t_0}=L+cB,\qquad
 h-\frac{c}{\lambda}|\cdot|=\frac1\lambda h_L,
\]
where \(B\) is the Euclidean unit ball and \(h\) is extended to
\(\R^n\) by homogeneity.

If \(x\in\partial(L+cB)\) has supporting unit normal \(u\), then
\(x-cu\) belongs to \(L\) and is the nearest point of \(L\) to \(x\).
Uniqueness and continuity of the metric projection onto \(L\) give
a unique continuous unit normal. Thus \(\partial K_{t_0}\), and hence
\(\partial K\), is \(C^1\).

\medskip
\noindent\emph{Higher regularity.}
Suppose that \(\partial K\) is of class \(C^k\), \(k\ge1\).
As in Huang, Slomka and Werner~\cite[Fact~2.7 and the proof
of Theorem~1.2]{HSW}, the sectional areas and first moments
depend \(C^k\)-smoothly on the parameters of a secant
hyperplane. This follows from the implicit function theorem
and integration in polar coordinates centred at a smoothly
varying interior point of each section.

It follows from \eqref{eq:first-var} that \(V_1\) is of class
\(C^{k+1}\) on secant planes. The implicit function theorem
then gives \(a(t_0,\cdot)\in C^{k+1}\) away from the origin
and, by homothety, the same regularity for \(h\).
Since \(h-(c/\lambda)|\cdot|\) is convex, the differential
of the inverse Gauss map
\(X(u)=h(u)u+\nabla_S h(u)\) satisfies
\[
 DX(u)=\nabla_S^2h(u)+h(u)\Id
 \geq\frac{c}{\lambda}\Id
 \qquad\text{on }u^\perp.
\]
Local inversion therefore gives a \(C^k\) Gauss map.
Since the first derivatives of a local boundary graph
are ratios of components of its normal, the graph is
of class \(C^{k+1}\). Starting with \(k=1\) and iterating,
we conclude that \(\partial K\) is \(C^\infty\) with
everywhere positive Gauss curvature.

The proof of Theorem~\ref{thm:main} uses only \(C^2_+\)
regularity, whereas the proof of
Theorem~\ref{thm:planar-general} uses \(C^3_+\) regularity.
Since the homothety assumption
implies that \(\partial K\) is of class \(C^\infty\) with
everywhere positive Gauss curvature, neither theorem requires an a priori regularity assumption on \(K\).

\section{Two affine variations and the meridian integral equation}
\label{sec:kernel}

Let \(K=-K\) in \(\R^n\), \(n\ge2\). Fix \(0<t<|K|/2\) such
that \(K_t=\lambda K\) and write \(A(u)=A(t,u)\) for the
\((n-1)\)-dimensional volume of the cutting section with unit
normal \(u\).

Recall that every trace-zero matrix \(M\) generates a one-parameter
family of volume-preserving linear transformations \(s\mapsto e^{sM}\),
since
\[
 \det(e^{sM})=e^{s\operatorname{tr}M}=1.
\]
The associated vector field \(x\mapsto Mx\) is divergence-free, since
\(\operatorname{div}(Mx)=\operatorname{tr}M=0\).

\begin{lemma}\label{lem:flux}
For every trace-zero matrix \(M\) and every \(u\in\Sph^{n-1}\),
\begin{equation}\label{eq:flux}
 \int_{\partial K\cap\{x\cdot u\ge\lambda h(u)\}}
      N(x)\cdot Mx\dd S(x)
   =\lambda A(u)\,u\cdot MX(u),
\end{equation}
where \(N(x)\) is the outer unit normal to \(\partial K\) at \(x\).
\end{lemma}
\begin{proof}
The outward unit normal along the cutting section is \(-u\).
Applying the divergence theorem to the cap, we obtain
\[
 \int_{\partial K\cap Q(t,u)}N(x)\cdot Mx\dd S(x)
 =\int_{S(t,u)}u\cdot Mx\dd S(x)
 =A(u)\,u\cdot M m(t,u).
\]
The assertion follows from \eqref{eq:MR_identities}.
\end{proof}

For the remainder of this section and in
Sections~\ref{sec:maximum} and~\ref{sec:conclusion}, let \(K\) be
a body of revolution in \(\R^n\), \(n\ge3\). Its centre of symmetry
lies on the axis of revolution, which we take along \(e_n\).
By transitivity of rotations on each sphere centred on the axis
in a hyperplane perpendicular to it, \(K\) is invariant under
\((x',z)\mapsto(Qx',z)\) for every \(Q\in O(n-1)\).

We exploit the affine invariance of the problem by considering two
volume-preserving linear deformations of \(K\). Each produces a
solution of the same homothety equation. The key observation is
that the meridional factors of the two flux integrands satisfy the
same integral equation with a nonnegative kernel.

Let \(I=(0,\pi/2)\). For \(-\pi/2<\theta<\pi/2\), write the outer
unit normal and the corresponding support point as
\[
 u(\theta,\omega)=(\cos\theta\,\omega,\sin\theta),\qquad
 X(\theta,\omega)=(R(\theta)\omega,Z(\theta)),\qquad
 \omega\in\Sph^{n-2}.
\]
Here \(\theta\) is the latitude of the outer normal, measured from
the equatorial hyperplane. By axial symmetry the support function is
independent of \(\omega\), so we write \(h(\theta)=h(u(\theta,\omega))\).
Composition of central symmetry with \((x',z)\mapsto(-x',z)\)
gives reflection in the equator. Consequently \(h,R\) are
even and \(Z\) is odd. Along a meridian, with
\(q=h+h''>0\),
\begin{align*}
 R&=h\cos\theta-h'\sin\theta,& Z&=h\sin\theta+h'\cos\theta,\\
 R'&=-q\sin\theta,& Z'&=q\cos\theta,
\end{align*}
where primes denote differentiation with respect to \(\theta\). In particular, \(R,Z>0\) on
\(I\), with \(Z(0)=0\) and \(R(\pi/2)=0\).

Using \(\phi\) for the latitude of integration and differentiating
\(X(\phi,\omega)\) with respect to \(\phi\), we obtain
\[
X_\phi=(R'(\phi)\omega,Z'(\phi))
=q(\phi)(-\sin\phi\,\omega,\cos\phi),
\]
and
\(
|X_\phi|=q(\phi).
\)
Thus the meridional length element is \(q(\phi)\dd\phi\),
and the surface area element
is \(q(\phi)R(\phi)^{n-2}\dd\phi\dd\sigma(\omega)\), since each angular
direction is scaled by \(R\).

In \eqref{eq:flux}, take the two trace-zero matrices
\(M_1=e_1\otimes e_n\) and \(M_2=e_n\otimes e_1\).
Since \((e\otimes f)X=\langle f,X\rangle e\), we have
\[
 M_1X(\phi,\omega)=Z(\phi)e_1,\qquad
 M_2X(\phi,\omega)=R(\phi)\omega_1e_n.
\]
Taking the scalar product with \(u(\phi,\omega)\), we see that
the flux integrands are \(\omega_1 B_i(\phi)\), where
\[
 B_1(\phi)=\cos\phi\,Z(\phi),\qquad
 B_2(\phi)=\sin\phi\,R(\phi).
\]
Both functions are odd in \(\phi\) and positive on \(I\).
Since \(M_i^2=0\), the corresponding transformations are precisely
the shears \(e^{sM_i}=\Id+sM_i\).

\begin{proposition}[The meridian integral equation]\label{prop:meridian}
The functions \(B_1\) and \(B_2\) satisfy the same integral
equation \eqref{eq:kernel}, with the kernel \(\mathcal L\) defined below.
\end{proposition}
\begin{proof}
Fix a cutting direction \(u_\theta=u(\theta,e_1)\), with
\(\theta\in I\), and write \(A(\theta)=A(u_\theta)\).
Consider the parallel on \(\partial K\) at latitude \(\phi\in I\).
By \eqref{eq:MR_identities}, the cap in direction \(u_\theta\) is
\[
 Q(t,u_\theta)=\{x\in K:\langle x,u_\theta\rangle\ge\lambda h(\theta)\}.
\]
Using the parametrizations of the cutting normal and the boundary point,
we obtain
\[
\begin{aligned}
\langle X(\phi,\omega),u(\theta,e_1)\rangle
&=R(\phi)\cos\theta\,\langle\omega,e_1\rangle
+Z(\phi)\sin\theta\\
&=R(\phi)\cos\theta\,\omega_1
+Z(\phi)\sin\theta.
\end{aligned}
\]
Thus the condition \(X(\phi,\omega)\in Q(t,u_\theta)\) becomes
\[
R(\phi)\cos\theta\,\omega_1
+Z(\phi)\sin\theta
\geq\lambda h(\theta).
\]
Since \(h(\theta)>0\), division by \(h(\theta)\) gives the upper-hemisphere
cap condition \(a\omega_1+b\ge\lambda\), where
\begin{equation}\label{eq:ab}
 a=\frac{\cos\theta\,R(\phi)}{h(\theta)},\qquad
 b=\frac{\sin\theta\,Z(\phi)}{h(\theta)}.
\end{equation}
Both \(a\) and \(b\) are positive. Let \(U=a+b\) and \(D=b-a\)
be the maximum and minimum, respectively, of the normalized scalar
product along the parallel at latitude \(\phi\) (see Figure~\ref{fig:projections}). Thus
\[
 D(\theta,\phi)\leq a\omega_1+b\leq U(\theta,\phi).
\]

\begin{figure}[htbp]
\centering
\begin{tikzpicture}[>=Stealth,thick,text=ink,line cap=round,line join=round,
  point/.style={circle,fill=#1,draw=white,line width=.55pt,inner sep=2.25pt},
  guide/.style={line width=.88pt,dash pattern=on 3.4pt off 2.6pt},
  lab/.style={font=\small\sffamily},every node/.style={inner sep=2.4pt}]
\def\A{4.35}\def\B{3.30}\def\ang{56}\def\Z{0.78}\def\ratio{0.49}
\pgfmathsetmacro{\X}{\A*sqrt(1-(\Z/\B)^2)}
\pgfmathsetmacro{\Hh}{sqrt((\A*cos(\ang))^2+(\B*sin(\ang))^2)}
\pgfmathsetmacro{\Dval}{(-\X*cos(\ang)+\Z*sin(\ang))/\Hh}
\pgfmathsetmacro{\Uval}{(\X*cos(\ang)+\Z*sin(\ang))/\Hh}
\coordinate (O) at (0,0);
\coordinate (Xm) at (-\X,\Z);
\coordinate (Xp) at (\X,\Z);
\coordinate (D) at (\ang:{\Dval*\Hh});
\coordinate (U) at (\ang:{\Uval*\Hh});
\coordinate (C) at (\ang:{\ratio*\Hh});
\coordinate (H) at (\ang:\Hh);
\coordinate (T) at ({\A*\A*cos(\ang)/\Hh},{\B*\B*sin(\ang)/\Hh});
\begin{scope}
  \clip (O) ellipse (\A cm and \B cm);
  \begin{scope}[rotate=\ang]
    \fill[wash] ({\ratio*\Hh},-6) rectangle (6,6);
  \end{scope}
\end{scope}
\draw[axis,thin,->] (-4.72,0) -- (4.92,0) node[right,text=muted] {$e_1$};
\draw[axis,thin,->] (0,-3.53) -- (0,3.94) node[above,text=muted] {$e_n$};
\draw[ink,line width=1.05pt] (O) ellipse (\A cm and \B cm);
\node at (-3.50,-1.47) {$K$};
\draw[ink,line width=1.1pt] (Xm)--(Xp);
\node[above,lab] at (-2.28,\Z) {$z=Z(\phi)$};
\node[above left,text=low] at (Xm) {$X_-$};
\node[right=2pt,text=high] at (Xp) {$X_+$};
\draw[guide,low] (Xm)--(D);
\draw[guide,high] (Xp)--(U);
\begin{scope}[rotate=\ang]
  \draw[cut,line width=1.12pt] ({\ratio*\Hh},4.77) -- ({\ratio*\Hh},-4.35);
  \draw[muted,line width=.8pt] (\Hh,1.35) -- (\Hh,-3.43);
  \draw[ink,line width=.90pt,->] (-3.17,0)--(5.05,0) node[above right] {$u_\theta$};
  \draw[low,thin] ({\Dval*\Hh},.18) -- ++(.18,0) -- ++(0,-.18);
  \draw[high,thin] ({\Uval*\Hh},-.18) -- ++(-.18,0) -- ++(0,.18);
  \draw[muted,thin] (\Hh,-.14)--++(-.14,0)--++(0,.14);
\end{scope}
\node[point=ink] at (T) {};
\node[point=low] at (Xm) {};
\node[point=high] at (Xp) {};
\node[point=low] at (D) {};
\node[point=high] at (U) {};
\node[point=cut] at (C) {};
\node[point=ink] at (H) {};
\node[below right,text=low] at (D) {$D$};
\node[above left,text=high] at (U) {$U$};
\node[above=4.4pt,xshift=-4pt,text=cut] at (C) {$\lambda$};
\node[above=4.4pt,xshift=-4pt] at (H) {$1$};
\node[below right] at (O) {$0$};
\draw[ink,thin] (.57,0) arc[start angle=0,end angle=\ang,radius=.57];
\node at (25:.86) {$\theta$};
\node[text=cut,lab,rotate={\ang-90},above] at (-2.07,3.56) {cutting line};
\node[text=muted,lab,rotate={\ang-90},above] at (3.91,1.78) {supporting line};
\def\unit{4.5}
\begin{scope}[yshift=-5.08cm]
  \draw[axis,thin,->] (-4.79,0)--(4.99,0);
  \draw[ink,line width=1.25pt] ({\unit*\Dval},0)--({\unit*\Uval},0);
  \foreach \v in {-1,0,1} {
    \draw[ink,thin] ({\v*\unit},.10)--({\v*\unit},-.10) node[below] {$\v$};}
  \foreach \a/\cc/\s in {\Dval/low/D,\ratio/cut/\lambda,\Uval/high/U} {
    \node[point=\cc] at ({\a*\unit},0) {};
    \node[below=3pt,text=\cc] at ({\a*\unit},0) {$\s$};}
  \node[above=4pt] at (0,0) {$\displaystyle s(x)=\frac{\langle x,u_\theta\rangle}{h(\theta)}$};
\end{scope}
\end{tikzpicture}
\caption{The normalized projections of \(X_-=X(\phi,-e_1)\)
and \(X_+=X(\phi,e_1)\) onto \(u_\theta\) are \(D\) and \(U\),
respectively.}
\label{fig:projections}
\end{figure}
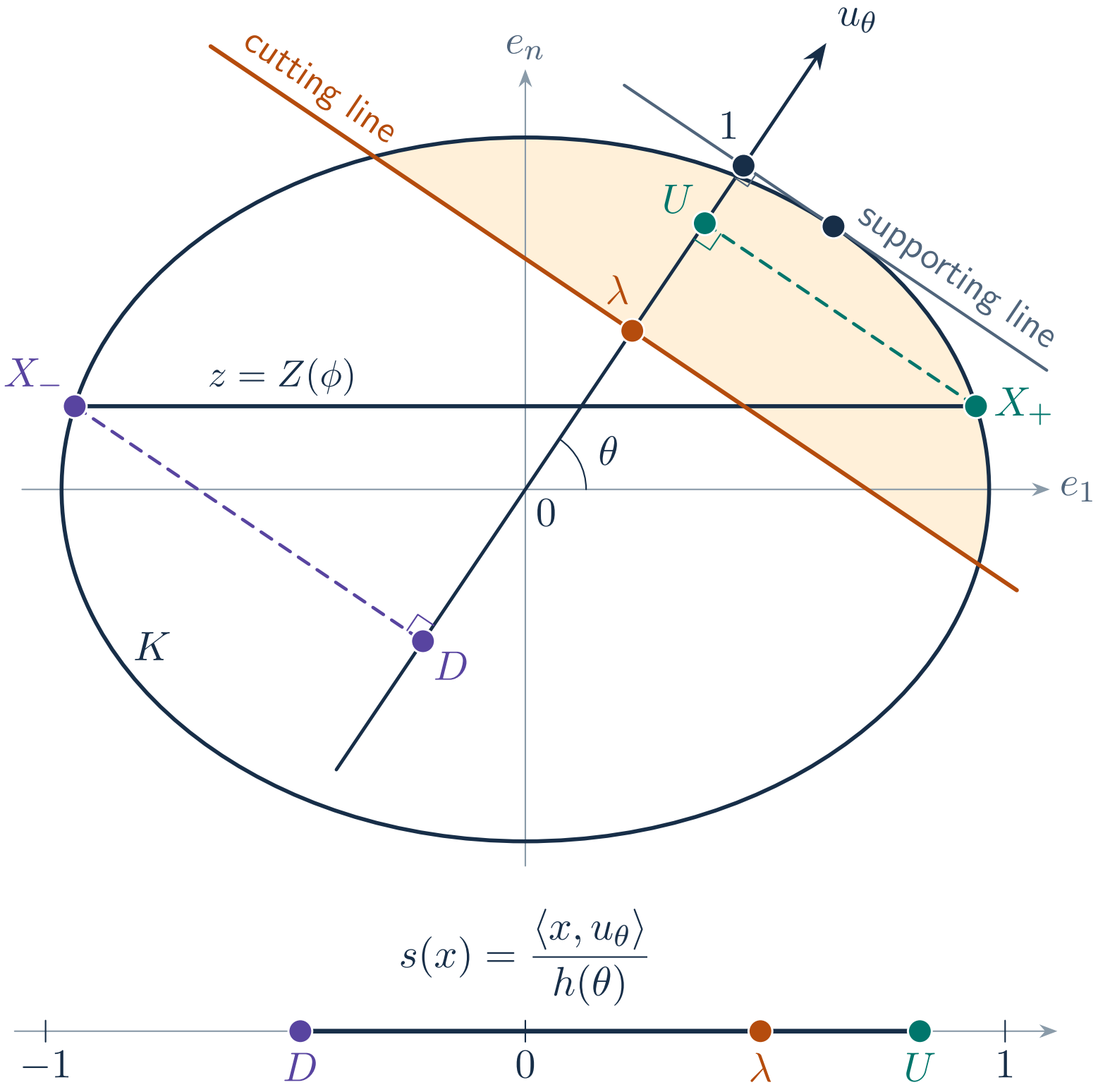

By equatorial symmetry, the change of variables \(\phi\mapsto-\phi\)
leaves \(a\) unchanged and reverses the signs of \(b\) and \(B_i\).
The lower-hemisphere cap condition thus becomes
\(a\omega_1-b\ge\lambda\), and the corresponding integral enters with
a minus sign. We therefore define
\[
 \mathcal L(\theta,\phi)=
 \int_{\Sph^{n-2}}\omega_1
 \left[\one_{\{a\omega_1+b\ge\lambda\}}-
       \one_{\{a\omega_1-b\ge\lambda\}}\right]\dd\sigma(\omega),
\]
and, applying \eqref{eq:flux} with \(M=M_i\) and \(u=u_\theta\),
we obtain, for \(i=1,2\),
\begin{equation}\label{eq:kernel}
 \lambda A(\theta)B_i(\theta)
 =\int_I \mathcal L(\theta,\phi)B_i(\phi)\dd\mu(\phi),\qquad
 \dd\mu(\phi)=q(\phi)R(\phi)^{n-2}\dd\phi.
\end{equation}
\end{proof}

For fixed \(\lambda\), the generating meridian thus determines the equation.

\begin{lemma}\label{lem:kernel}
The kernel \(\mathcal L\) is nonnegative and is strictly positive
precisely when \(D(\theta,\phi)<\lambda<U(\theta,\phi)\).
\end{lemma}
\begin{proof}
Since \(a>0\), we can rewrite
\[
\mathcal{L}(\theta,\phi)
=\int_{\{\omega_1\geq(\lambda-b)/a\}}\omega_1\,d\sigma (\omega)
-\int_{\{\omega_1\geq(\lambda+b)/a\}}\omega_1\,d\sigma (\omega).
\]
It therefore suffices to compute
\[
F(s)=\int_{\Sph^{n-2}}\omega_1
\mathbf 1_{\{\omega_1\geq s\}}\,d\sigma(\omega).
\]
Parametrize \(\Sph^{n-2}\) by
\[
\omega=(t,\sqrt{1-t^2}\,\eta),
\qquad -1<t<1,\quad \eta\in \Sph^{n-3},
\]
where \(t=\omega_1\).

The spherical area element is
\(
d\sigma(\omega)
=(1-t^2)^{\frac{n-4}{2}}\,dt\,d\sigma(\eta),
\)
so for \(-1<s<1\), we obtain
\[
F(s)
=|\Sph^{n-3}|\int_s^1
t(1-t^2)^{\frac{n-4}{2}}\,dt
=-\frac{|\Sph^{n-3}|}{n-2}
\left[(1-t^2)^{\frac{n-2}{2}}\right]_s^1
=\frac{|\Sph^{n-3}|}{n-2}
(1-s^2)^{\frac{n-2}{2}}.
\]
For \(s\ge1\) the integration region has measure zero, while for
\(s\le-1\) the integral over the whole sphere vanishes by symmetry.
Thus \(F(s)=0\) for \(|s|\ge1\).

Putting \(p=(n-2)/2\) and \(c_n=|\Sph^{n-3}|/(n-2)>0\),
we obtain
\begin{equation}\label{eq:coefficient}
 \mathcal L(\theta,\phi)=c_n\left[
 \left(1-\frac{(\lambda-b)^2}{a^2}\right)_+^{p}
 -\left(1-\frac{(\lambda+b)^2}{a^2}\right)_+^{p}\right].
\end{equation}
Here \(r_+=\max\{r,0\}\). Since \(a,b,\lambda>0\), the coefficient is nonnegative and
is strictly positive precisely when
\begin{equation}\label{eq:positive-n}
 D(\theta,\phi)<\lambda<U(\theta,\phi).
\end{equation}
\end{proof}

For later use, the meridian formulas and \eqref{eq:ab} give
\begin{equation}\label{eq:monotonicities}
\begin{aligned}
 \partial_\phi U
 &=\frac{q(\phi)\sin(\theta-\phi)}{h(\theta)},\\
 \partial_\phi D
 &=\frac{q(\phi)\sin(\theta+\phi)}{h(\theta)}>0,\\
 \partial_\theta D
 &=\frac{R(\theta)Z(\phi)+Z(\theta)R(\phi)}
 {h(\theta)^2}>0.
\end{aligned}
\end{equation}
Moreover, we also note that \(U(\theta,\theta)=1\), and the diagonal function
\(\theta\mapsto D(\theta,\theta)\) increases strictly from
\(-1\) to \(1\).

\section{Maximum principle}\label{sec:maximum}

The quotient \(w=B_1/B_2\) is positive on \(I\) and extends
continuously to \([0,\pi/2]\). Indeed, the derivative formulas give
\(w(0)=q(0)/R(0)\) and \(w(\pi/2)=Z(\pi/2)/q(\pi/2)\).

\begin{lemma}\label{lem:average}
The quotient \(w\) satisfies \eqref{eq:average}, where \(P_\theta\)
is a probability measure for each \(\theta\in I\). If \(w\) attains
its global maximum or minimum at \(\theta\in I\), it takes the same
value at every \(\phi\) in the strict positivity region of
\(\mathcal L(\theta,\cdot)\).
\end{lemma}
\begin{proof}
Recalling \eqref{eq:kernel}, divide the integral equation for $B_1$ by that
for $B_2$ and use $B_1(\phi)=w(\phi)B_2(\phi)$ to obtain
the averaging equation
\begin{equation} \label{eq:average}
 w(\theta)=\int_I w(\phi)\,dP_\theta(\phi),
 \qquad
 dP_\theta(\phi)=
 \frac{\mathcal L(\theta,\phi)B_2(\phi)}
 {\lambda A(\theta)B_2(\theta)}\,d\mu(\phi).
\end{equation}
For each fixed $\theta\in I$, the measure $P_\theta$ is
nonnegative by the nonnegativity of $\mathcal L$ and the
positivity of $B_2$. Moreover, the integral equation for $B_2$
gives
\[
 \int_I dP_\theta(\phi)
 =\frac{1}{\lambda A(\theta)B_2(\theta)}
 \int_I \mathcal L(\theta,\phi)B_2(\phi)\,d\mu(\phi)
 =1.
\]
Thus $P_\theta$ is a probability measure, and $w(\theta)$ is
a weighted average of the values of $w$ on $I$.

This observation allows us to apply a maximum principle to
establish the constancy of $w$. Indeed, suppose that $w$ attains
its global maximum $M$ at some $\theta\in I$. By
\eqref{eq:average},
\[
 0=\int_I \bigl(M-w(\phi)\bigr)\,dP_\theta(\phi).
\]
Since the integrand is nonnegative, we have $w(\phi)=M$
for $P_\theta$-almost every $\phi\in I$. Moreover, since
$B_2(\phi)>0$ and $d\mu(\phi)=q(\phi)R(\phi)^{n-2}\,d\phi$
has a strictly positive density on $I$, every nonempty open
subinterval of the strict positivity region of
$\mathcal L(\theta,\cdot)$ has positive $P_\theta$-measure.
By continuity of $w$, it follows that $w(\phi)=M$ throughout
this region. The argument for the global minimum is the same.
\end{proof}

\subsection{Connectedness of the interval of diagonal positivity}

Let \(\theta_1\) be the unique solution of
\(D(\theta_1,\theta_1)=\lambda\). Set
\[
 I_-=(0,\theta_1),\qquad I_+=[\theta_1,\pi/2).
\]
By \eqref{eq:monotonicities}, if
\(\theta,\phi\in I_+\), then
\[
 D(\theta,\phi)\ge D(\theta_1,\theta_1)=\lambda .
\]
Thus, by \eqref{eq:positive-n}, the kernel vanishes on \(I_+\times I_+\). In particular,
\begin{equation}\label{eq:lower}
 P_\theta(I_-)=1,\qquad
 w(\theta)=\int_{I_-}w(\phi)\dd P_\theta(\phi)
 \qquad(\theta\in I_+).
\end{equation}
Thus every value of \(w\) on \(I_+\) lies between its minimum
and maximum on the compact interval \([0,\theta_1]\).

\begin{proposition}\label{prop:higher}
The meridian integral equation implies that \(w\) is constant on \(I\).
\end{proposition}
\begin{proof}
Suppose \(w\) is nonconstant. By \eqref{eq:lower}, it is nonconstant
on \([0,\theta_1]\). Choose one of its two extremal values on this
interval, say \(M\), that differs from \(w(0)\). It is a global
extremal value by \eqref{eq:lower}, and is attained in \((0,\theta_1]\).
If it is attained at \(\theta_1\), the average in \eqref{eq:lower}
forces \(w=M\) almost everywhere with respect to \(P_{\theta_1}\)
on \(I_-\). Thus in all cases
\[
 E=\{\theta\in I_-:w(\theta)=M\}
\]
is nonempty. It is relatively closed by continuity. For every
\(\theta\in I_-\) we have
\[
 D(\theta,\theta)<\lambda<1=U(\theta,\theta).
\]
The strict inequalities persist for all \(\phi\) sufficiently close
to \(\theta\). Lemma~\ref{lem:average} therefore makes \(E\)
relatively open in \(I_-\). By connectedness, \(E=I_-\). Letting
\(\theta\downarrow0\) gives \(M=w(0)\), a contradiction.
\end{proof}

\section{The convex body is an ellipsoid}\label{sec:conclusion}

\begin{proof}[Proof of Theorem~\ref{thm:main}]
By Proposition~\ref{prop:higher}, \(w=B_1/B_2\) is constant on
\(I\). Thus there exists \(c>0\) such that
\(\cos\theta\,Z(\theta)=c\sin\theta\,R(\theta)\) for all \(\theta\in I\).
The meridian formulas give
\[
 \frac{h'(\theta)}{h(\theta)}
   =\frac{(c-1)\sin\theta\cos\theta}
           {\cos^2\theta+c\sin^2\theta}.
\]
Integrating and using continuity at the endpoints, we obtain
\[
 h(\theta)=h(0)\sqrt{\cos^2\theta+c\sin^2\theta},
 \qquad 0\leq\theta\leq\pi/2.
\]
This is the support function of an ellipse in the meridional plane.
Set \(a_0=h(0)\). Since \(|u'|=\cos\theta\) and \(u_n=\sin\theta\)
for \(u=(\cos\theta\,\omega,\sin\theta)\), symmetry gives
\[
 h(u)=a_0\sqrt{|u'|^2+cu_n^2},
 \qquad u=(u',u_n)\in\Sph^{n-1}\subset\R^{n-1}\times\R.
\]

This is precisely the support function of the ellipsoid of revolution
\[
\frac{|x'|^2}{a_0^2}+\frac{x_n^2}{ca_0^2}\leq1,
\]
with equatorial semiaxis \(a_0\) and axial semiaxis \(a_0\sqrt c\).
The assertions about affine images and the converse follow from
the affine covariance of the floating body established in the introduction.
\end{proof}

\section{The centrally symmetric planar case}\label{sec:planar-general}

To prove Theorem~\ref{thm:planar-general}, we return to the
affine variations of Section~\ref{sec:kernel}, using only central
symmetry.  For a trace-zero matrix \(M\), let
\[
 f_M(\theta)=u(\theta)\cdot MX(\theta)
\]
be the normal velocity of \(\partial K\) under the
area-preserving deformation \(s\mapsto e^{sM}K\) at \(s=0\).
 In place of the quotient of two positive functions on a
meridian, we will consider the normal velocities corresponding to a
basis of the space of trace-zero matrices and we will show that
these velocities are linearly dependent by considering their zeros.

\begin{figure}[htbp]
\centering
\begin{tikzpicture}[scale=1.03,x=1cm,y=1cm,font=\small,line cap=round,line join=round]
\foreach \lam/\offset in {0.72/0,0.50/7.3}{
 \begin{scope}[xshift=\offset cm]
  \pgfmathsetmacro{\rx}{2.72}
  \pgfmathsetmacro{\ry}{1.74}
  \pgfmathsetmacro{\mx}{\rx*\lam}
  \pgfmathsetmacro{\my}{\ry*sqrt(1-\lam*\lam)}
  \coordinate (A) at (-\rx,0);
  \coordinate (B) at (\mx,-\my);
  \coordinate (C) at (\mx,\my);
  \coordinate (M) at (\mx,0);
  \coordinate (O) at (0,0);
  \coordinate (G) at ({(2*\lam-1)*\rx/3},0);
  \draw[ink,line width=.85pt] (O) ellipse[x radius=\rx cm,y radius=\ry cm];
  \draw[high,fill=high!6,line width=.85pt] (O)
    ellipse[x radius=\mx cm,y radius=\ry*\lam cm];
  \draw[ink!60,densely dashed] (A)--(\rx,0);
  \draw[cut,line width=1.05pt] (A)--(B)--(C)--cycle;
  \fill[ink] (A) circle(1.55pt) node[left] {\(z_1\)};
  \fill[ink] (B) circle(1.55pt) node[below right] {\(z_2\)};
  \fill[ink] (C) circle(1.55pt) node[above right] {\(z_3\)};
  \fill[ink] (\rx,0) circle(1.55pt) node[right] {\(x\)};
  \fill[high] (M) circle(2pt) node[above left] {\(\lambda x\)};
  \ifdim\lam pt>.6pt
   \fill[ink] (O) circle(1.35pt) node[below left] {\(O\)};
   \fill[cut] (G) circle(1.6pt) node[below right] {\(G\)};
   \node[ink] at (0,-2.17) {\(\lambda=0.72\)};
  \else
   \fill[high] ({(\mx-\rx)/2},{\my/2}) circle(2pt);
   \fill[high] ({(\mx-\rx)/2},{-\my/2}) circle(2pt);
   \fill[ink] (O) circle(1.35pt) node[below] {\(O=G\)};
   \node[ink] at (0,-2.17) {\(\lambda=1/2\)};
  \fi
 \end{scope}
}
\end{tikzpicture}
\caption{The triangle \(z_1z_2z_3\) for an ellipse \(K\) with
centre \(O\). The inner ellipse is \(\lambda K\), and \(G\) is
the centroid of the triangle. On the left, the cutting chord
\([z_2,z_3]\) is tangent to \(\lambda K\) at \(\lambda x\).
On the right, \(G=O\) and all three sides are tangent at their
midpoints.}
\label{fig:triangles}
\end{figure}
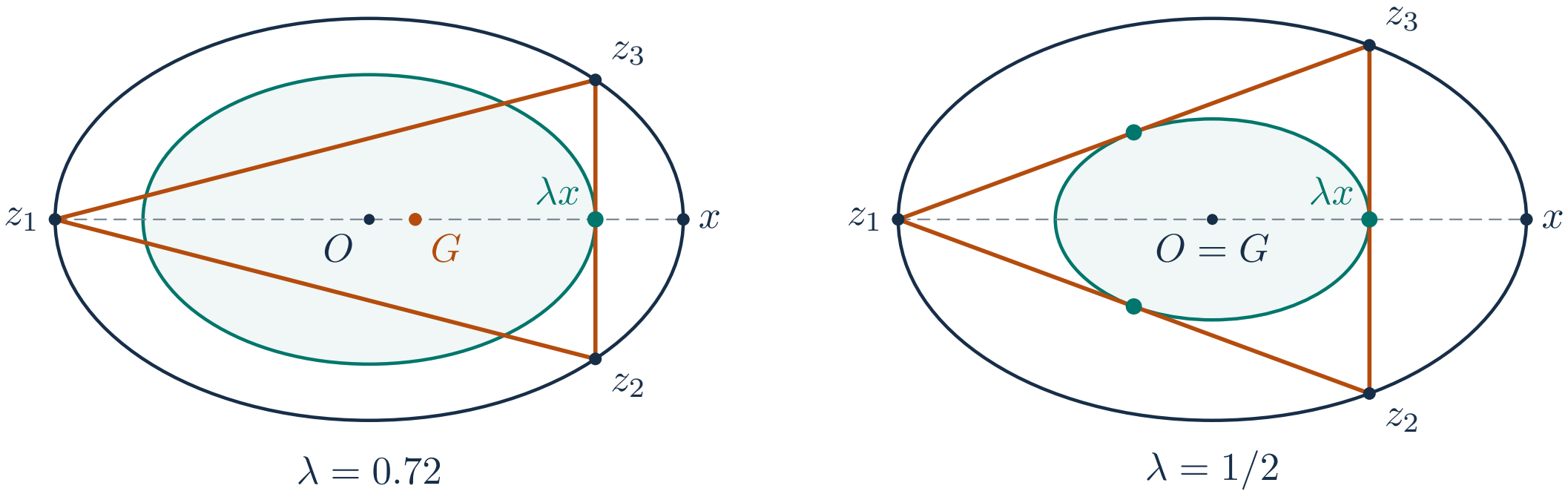

As before, we take the centre of symmetry to be the origin and
write \(K_t=\lambda K\), \(0<\lambda<1\). By
Section~\ref{sec:regularity}, \(\partial K\) is smooth and has
everywhere positive curvature. Let \(x=X(u)\) and denote the
endpoints of the cutting chord \(S(t,u)\) by \(Y_-\) and \(Y_+\).
By \eqref{eq:MR_identities},
\begin{equation}\label{eq:pl-midpoint}
 Y_-+Y_+=2\lambda x.
\end{equation}
The three points
\[
 z_1=-x,\qquad z_2=Y_-,\qquad z_3=Y_+
\]
form a triangle inscribed in \(K\). Its centroid is
\(G=(2\lambda-1)x/3\), and the side opposite \(z_1\) is tangent
to \(\lambda K\) at its midpoint (see Figure~\ref{fig:triangles}).

\subsection{The case \texorpdfstring{\(\lambda=1/2\)}{of ratio 1/2}}

When \(\lambda=1/2\), the centroid of the triangle is the origin.
We first show that \emph{each} side is tangent to \(\tfrac12 K\)
at its midpoint. This gives a short geometric proof of
Theorem~\ref{thm:planar-general} for this particular ratio.
Although covered by the general argument, this special case
provided the geometric insight that led to the proof for
arbitrary \(\lambda\).

A nonzero point \(m\in\operatorname{int}K\) is the midpoint
of a unique chord of \(K\). To see this, take \(m=(a,0)\), \(a>0\),
after a rotation. By central symmetry the endpoints of such a
chord are precisely the common points of \(\partial K\) and
\(2m+\partial K\). These occur at the heights at which the
horizontal chord of \(K\) has length \(2a\). This length is an
even, strictly concave function of the height, by central symmetry
and strict convexity. It is greater than \(2a\) at height zero and
vanishes at the extreme heights. There are therefore exactly two
common points, interchanged by reflection in \(m\).

Since \(z_1+z_2+z_3=0\),
the midpoint of the side opposite \(z_i\) is \(-z_i/2\).
By \eqref{eq:pl-midpoint} and uniqueness, this side is the cutting
chord corresponding to the support point \(-z_i\). Thus the
triangle is circumscribed about \(\tfrac12 K\), since the origin
lies inside the triangle. In particular, by central symmetry, the
tangent to \(\partial K\) at each vertex is parallel to the
opposite side.

Let \(z_1(s)\) traverse \(\partial K\) once, with \(s\) denoting
arc length. The other two vertices vary smoothly since the cutting
line meets \(\partial K\) transversely. We have
\[
 z_1'=a_1(z_2-z_3),\qquad z_2'=a_2(z_3-z_1),\qquad
 z_3'=a_3(z_1-z_2).
\]
Differentiating \(z_1+z_2+z_3=0\) gives \(a_1=a_2=a_3\), since
any two side directions are linearly independent. Their common value \(a(s)\)
never vanishes, as \(|z_1'|=1\). Changing the parameter by
\(\mathrm d\tau/\mathrm ds=a(s)\) and denoting differentiation
with respect to \(\tau\) by a dot, we obtain
\[
 \ddot z_1=\dot z_2-\dot z_3=(z_3-z_1)-(z_1-z_2)=-3z_1.
\]
Hence \(z_1=P\cos(\sqrt{3}\,\tau)+Q\sin(\sqrt{3}\,\tau)\) for
two fixed vectors \(P,Q\). They are linearly independent since
\(\partial K\) is not contained in a line. Since \(z_1\) returns to its initial point and \(\tau\) is
strictly monotone, the change in \(\sqrt{3}\,\tau\) is a nonzero
multiple of \(2\pi\). Thus \(\partial K\) is the entire ellipse.

\subsection{The cutting chord and the zeros of a normal velocity}

For an arbitrary \(\lambda\), we retain the triangle
\(-x,Y_-,Y_+\), but use only the tangency of the side
\([Y_-,Y_+]\). We will see that, under a condition on the number
of sign changes, a double zero of a normal velocity at the first
vertex forces a double zero at each of the other two vertices.

Put \(u(\theta)=(\cos\theta,\sin\theta)\), \(v(\theta)=u'(\theta)\)
and abbreviate \(X(u(\theta))\), \(h(u(\theta))\) and \(A(u(\theta))\)
to \(X(\theta)\), \(h(\theta)\) and \(A(\theta)\), respectively.
Here \(A(\theta)\) is the length of the cutting chord. We have
\[
 X'(\theta)=q(\theta)v(\theta),\qquad q=h+h''>0,\qquad
 X(\theta+\pi)=-X(\theta).
\]
Write \(Y_-=X(\alpha(\theta))\), \(Y_+=X(\beta(\theta))\), in
the order in which the positively oriented cap arc runs from
\(Y_-\) through \(X(\theta)\) to \(Y_+\). Choose the lifts so that
\begin{equation}\label{eq:pl-order}
 \alpha(\theta)<\theta<\beta(\theta)<\alpha(\theta)+\pi .
\end{equation}
Indeed, the cap lies in the open half-plane \(x\cdot u(\theta)>0\)
and hence contains no antipodal pair. If \(\beta-\alpha\geq\pi\),
the arc would contain both \(X(\alpha)\) and
\(X(\alpha+\pi)=-X(\alpha)\). The endpoints depend smoothly
on \(\theta\) by transversality. Moreover,
\[
 X(\alpha)=\lambda X(\theta)-\tfrac12 A(\theta)v(\theta),\qquad
 X(\beta)=\lambda X(\theta)+\tfrac12 A(\theta)v(\theta).
\]
Differentiating \(u(\theta)\cdot X(\gamma(\theta))=\lambda h(\theta)\)
and using \(h'(\theta)=v(\theta)\cdot X(\theta)\), we obtain
\begin{equation}\label{eq:pl-speeds}
 q(\alpha)\sin(\theta-\alpha)\alpha'
 =q(\beta)\sin(\beta-\theta)\beta'=\tfrac12 A(\theta).
\end{equation}
In particular both endpoints move in the positive direction.

For a trace-zero matrix \(M\), let
\(f_M(\theta)=u(\theta)\cdot MX(\theta)\).
Then \(f=f_M\) satisfies
\begin{equation}\label{eq:pl-flux}
 \lambda A(\theta)f(\theta)
 =\int_{\alpha(\theta)}^{\beta(\theta)}f(\phi)q(\phi)\dd\phi,
 \qquad \int_0^\pi f(\phi)q(\phi)\dd\phi=0 .
\end{equation}
The first identity follows from Lemma~\ref{lem:flux}.
By central symmetry, both \(f\) and \(q\) are
\(\pi\)-periodic. Thus the second integral is half the
total flux of the divergence-free vector field
\(x\mapsto Mx\) through \(\partial K\), which vanishes
by the divergence theorem.

We count the zeros of \(f\) on \(\R/\pi\mathbb Z\), thus
identifying antipodal points of \(\partial K\). By a double
zero we mean a zero of order exactly two.

\begin{lemma}\label{lem:pl-propagation}
Suppose a \(C^2\), \(\pi\)-periodic solution \(f\) of
\eqref{eq:pl-flux} has exactly two simple zeros and all its other
zeros are double. If \(\theta_0\) is a double zero, then
\(\alpha(\theta_0)\) and \(\beta(\theta_0)\) are also double zeros.
\end{lemma}
\begin{proof}
Put \(a=\alpha(\theta_0)\) and \(b=\beta(\theta_0)\).
The two identities in \eqref{eq:pl-flux} give
\[
 \int_a^b f(\phi)q(\phi)\dd\phi
 =\int_b^{a+\pi}f(\phi)q(\phi)\dd\phi=0 .
\]
Since \(q>0\) and all zeros are isolated, \(f\) changes sign in
each of the two open intervals. Each must therefore contain one
of the two simple zeros. In particular neither endpoint is a
simple zero. If both endpoint values are nonzero, they have
opposite signs, since \(f\) changes sign just once in \((a,b)\).
Thus \(f(a)f(b)\leq0\).

Differentiating the first identity in \eqref{eq:pl-flux} at
\(\theta_0\), where \(f=f'=0\), yields
\[
 f(b)q(b)\beta'(\theta_0)=f(a)q(a)\alpha'(\theta_0).
\]
By \eqref{eq:pl-speeds}, both coefficients are positive.  Hence
\(f(a)=f(b)=0\) and, as the two simple zeros lie in the interiors of the
complementary arcs, both endpoint zeros must be double.
\end{proof}

By \eqref{eq:pl-order}, these three zeros are distinct modulo
\(\pi\). They correspond to the vertices of our triangle, since
\(f(\theta_0+\pi)=f(\theta_0)\).

\subsection{The three affine variations}

We take the planar shears generated by \(e_1\otimes e_2\)
and \(e_2\otimes e_1\), as in Section~\ref{sec:kernel}. To the
sum and difference of these matrices we adjoin a diagonal
trace-zero matrix. The resulting matrices form a basis of the space of trace-zero
\(2\times2\) matrices. We denote them by
\[
 M_1=\begin{pmatrix}1&0\\0&-1\end{pmatrix},\qquad
 M_2=\begin{pmatrix}0&1\\1&0\end{pmatrix},\qquad
 M_3=\begin{pmatrix}0&-1\\1&0\end{pmatrix}.
\]
Write \(X(\theta)=r(\theta)u(\psi(\theta))\), with \(r>0\) and
\(|\psi(\theta)-\theta|<\pi/2\), which is possible since \(h>0\).
Then
\[
 \psi'(\theta)=\frac{\det(X(\theta),X'(\theta))}{r(\theta)^2}
             =\frac{h(\theta)q(\theta)}{r(\theta)^2}>0,\qquad
 \psi(\theta+\pi)=\psi(\theta)+\pi .
\]
Consequently \(y=\theta+\psi(\theta)\) increases strictly and
satisfies \(y(\theta+\pi)=y(\theta)+2\pi\). It gives a smooth
change of variable from \(\R/\pi\mathbb Z\) to
\(\R/2\pi\mathbb Z\). The reason for this choice is that
\begin{equation}\label{eq:pl-modes}
 \frac{f_{M_1}(\theta)}{r(\theta)}=\cos y,\qquad
 \frac{f_{M_2}(\theta)}{r(\theta)}=\sin y,\qquad
 \frac{f_{M_3}(\theta)}{r(\theta)}=\sin(\theta-\psi(\theta)),
\end{equation}
 and neither division by \(r\) nor the change of variable affects the
orders of the zeros. The following elementary observation allows
us to choose a linear combination to which
Lemma~\ref{lem:pl-propagation} applies.

\begin{lemma}\label{lem:pl-choice}
Let \(g\) be a \(C^2\) function on \(\R/2\pi\mathbb Z\) which is
linearly independent of \(\cos y,\sin y\). Suppose that every
function
\[
 F_{a,b}(y)=g(y)+a\cos y+b\sin y,\qquad a,b\in\R,
\]
takes both signs. For some \(a,b\), the function \(F_{a,b}\)
has exactly two simple zeros, one or two double zeros and no
other zeros.
\end{lemma}
\begin{proof}
Let \(e(y)=(\cos y,\sin y)\). We want to identify all pairs of coefficients \((a,b)\) for which \(F_{a,b}\) has a multiple zero. These pairs form a curve in the coefficient plane. Indeed, solving \(F_{a,b}(y)=F_{a,b}'(y)=0\)
for the coefficients gives the curve
\[
 (a,b)=\Gamma(y)=-g(y)e(y)-g'(y)e'(y),\qquad
 \Gamma'(y)=-(g+g'')(y)e'(y).
\]
At such a zero \(F_{a,b}''(y)=(g+g'')(y)\). In particular,
writing \(\Gamma=(\Gamma_1,\Gamma_2)\), we have
\(\Gamma_1'=(g+g'')\sin y\), so \(\Gamma_1\) is nonconstant, since otherwise, by
continuity, \(g''+g\equiv0\), contradicting the linear
independence of \(g\), \(\cos y\) and \(\sin y\).

In particular, when \((a,b)=\Gamma(y)\), we have
\[
 \Gamma'(y)\ne0
 \quad\Longleftrightarrow\quad
 F_{a,b}''(y)\ne0.
\]
Thus a regular point of the coefficient curve corresponds
to a zero of multiplicity exactly two.

Choose a regular value \(a\) in the interior of the range of
\(\Gamma_1\), avoiding also the first coordinates of all transverse
self-intersections of \(\Gamma\). Such a choice is possible.
Indeed, the critical values of \(\Gamma_1\) form a set of measure
zero by Sard's theorem in dimension one. Also, each pair \((y,z)\)
with \(\Gamma(y)=\Gamma(z)\) and linearly independent derivatives
is an isolated zero of the map
\((y,z)\mapsto\Gamma(y)-\Gamma(z)\), by the inverse function
theorem. There are at most countably many such pairs.

The set \(\Gamma_1^{-1}(a)\) is nonempty and finite. Let
\[
 b_*=\max\{\Gamma_2(y):\Gamma_1(y)=a\}.
\]
For \(b>b_*\) all zeros of \(F_{a,b}\) are simple. Their number
is locally constant by the implicit function theorem and
compactness, and is two for large \(b\), since
\(F_{a,b}/b\to\sin y\) in \(C^1\). Hence it is two throughout
\((b_*,\infty)\).

At \(b=b_*\) there is at least one multiple zero. Each multiple
zero is double by the choice of \(a\) as a regular value, since
\(\Gamma_1'(y)=F_{a,b_*}''(y)\sin y\) at each such zero.

There can be at most two double zeros. Indeed, if
\(y_1,y_2,y_3\) were three distinct such zeros modulo \(2\pi\),
then
\[
 \Gamma(y_1)=\Gamma(y_2)=\Gamma(y_3)=(a,b_*).
\]
By our choice of \(a\), the tangent vectors at these
parameters must be pairwise parallel. Since
\[
 \Gamma'(y)=-(g+g'')(y)e'(y)\ne0
\]
at each of these parameters, this would imply
\(y_i-y_j\in\pi\mathbb Z\) for every \(i,j\), which is
impossible for three distinct parameters modulo \(2\pi\).

Finally, each simple zero persists for \(b\) slightly larger
than \(b_*\), so there are at most two simple zeros. There
must be at least two, since \(F_{a,b_*}\) takes both signs
and its double zeros do not change sign.
\end{proof}

We can now complete the proof of the second theorem.

\begin{proof}[Proof of Theorem~\ref{thm:planar-general}]
Let \(g(y)=\sin(\theta-\psi(\theta))\), with \(\theta\) expressed
as a function of \(y\). If \(g\) were independent of \(\cos y\)
and \(\sin y\), then for every \(a,b\) the normal velocity
\[
 f_{M_3+aM_1+bM_2}(\theta)
 =r(\theta)\bigl(g(y)+a\cos y+b\sin y\bigr)
\]
would be nontrivial and hence would take both signs by
\eqref{eq:pl-flux}. Lemma~\ref{lem:pl-choice} would give a
normal velocity with two simple zeros and either one or two
double zeros modulo \(\pi\). But Lemma~\ref{lem:pl-propagation},
applied at any of its double zeros, gives at least three distinct
double zeros modulo \(\pi\), a contradiction.

Thus \(g(y)=a\cos y+b\sin y\) for some \(a,b\in\R\).
By \eqref{eq:pl-modes} the nonzero trace-zero matrix
\(M=M_3-aM_1-bM_2\) satisfies \(f_M\equiv0\). Thus
\(MX(\theta)\) is tangent to \(\partial K\) for every \(\theta\).
Consider the quadratic form \(Q(z)=\det(z,Mz)\). Since
\(\operatorname{tr}M=0\), the bilinear form \(\det(z,Mw)\) is
symmetric in \(z,w\). Hence
\[
 \frac{\mathrm d}{\mathrm d\theta}Q(X(\theta))
 =2\det(X'(\theta),MX(\theta))=0 .
\]
Denote by \(d\) the constant value of \(Q\) on \(\partial K\).
The form \(Q\) is nonzero, since otherwise \(M\) would preserve
every line through the origin and would therefore be a scalar
multiple of the identity, \(M=c\,\mathrm{Id}\), contradicting
\(M\ne0\) and \(\operatorname{tr}M=0\).

Since \(Q\) is homogeneous of degree two, denoting by \(\rho_K\)
the radial function of \(K\), we have
\[
 d=Q(\rho_K(v)v)=\rho_K(v)^2Q(v),
 \qquad v\in\Sph^1.
\]
Consequently, \(d\ne0\) and
\[
 \frac{Q(v)}{d}=\frac{1}{\rho_K(v)^2}>0.
\]
Thus \(Q/d\) is positive definite and
\(K=\{z\in\R^2:Q(z)/d\leq1\}\) is an ellipse.
\end{proof}

\subsection{A consequence for the integral equation}

In the proof, we used the vanishing of the total flux. We can now
describe all even solutions of the first equation in
\eqref{eq:pl-flux} without imposing this additional condition.

\begin{corollary}\label{cor:pl-dimension}
Let \(K\) be as in Theorem~\ref{thm:planar-general}, with centre
at the origin and \(K_t=\lambda K\). The space of continuous even functions \(f\) on \(\Sph^1\) satisfying
\[
 \int_{\partial K\cap Q(t,u)}f(N(x))\dd S(x)
       =\lambda A(u)f(u),\qquad u\in\Sph^1,
\]
has dimension two and is spanned by the normal velocities
corresponding to \(M_1\) and \(M_2\).
\end{corollary}
\begin{proof}
By \eqref{eq:pl-modes}, these two solutions are independent.
By Theorem~\ref{thm:planar-general}, it suffices to compute the
dimension for an ellipse. Under an invertible linear map \(L\),
a normal \(u\) becomes \(u_L=L^{-\mathsf T}u/|L^{-\mathsf T}u|\)
and the corresponding length element is multiplied by
\(|\det L|\,|L^{-\mathsf T}u|\). Applying this to both the cap
arc and the chord shows that
\(f_L(u_L)=f(u)/|L^{-\mathsf T}u|\) identifies the two solution
spaces, with \(t\) replaced by \(|\det L|t\).

On the unit disk, putting \(\delta=\arccos\lambda\in(0,\pi/2)\),
we obtain
\[
 \int_{\theta-\delta}^{\theta+\delta} f(\phi)\dd\phi
      =\sin(2\delta)f(\theta).
\]
As observed in~\cite[Section~4]{ANRSY} in the context of
the linearization of the homothety equation at the unit disk,
the only even Fourier modes satisfying this equation are
the second harmonics. We include the argument for
completeness.

The constant Fourier coefficient vanishes since
\(2\delta>\sin(2\delta)\). For the frequencies \(2j\), \(j\geq1\),
the multiplier on the left is \(\sin(2j\delta)/j\).
For \(j\geq2\), \(|\sin(2j\delta)|<j\sin(2\delta)\), by summing
the geometric progression of \(j\) unit complex numbers with
successive ratio \(e^{4\mathrm i\delta}\ne1\). Since \(f\) is
\(\pi\)-periodic, only \(\cos 2\theta\) and \(\sin 2\theta\)
remain.
\end{proof}

\section*{Acknowledgements}
I would like to thank Dima Ryabogin for suggesting the study of the
homothety conjecture for bodies of revolution and for many useful discussions.

\section*{Declaration of AI usage}
The author used OpenAI's ChatGPT to explore proof strategies,
develop and simplify parts of the argument, and assist with the
exposition and the preparation of the figures. The author takes
full responsibility for the content of the paper.

\end{document}